\documentclass[12pt]{amsart}
\usepackage[a4paper, margin=2.5cm]{geometry}
\usepackage{lmodern}
\usepackage[T1]{fontenc}
\usepackage[utf8]{inputenc}
\usepackage{amsmath, amssymb, amsthm}
\usepackage{tikz}
\usepackage{tikz-cd}
\definecolor{dblue}{rgb}{0,0,.6}
\usepackage[colorlinks = true,
linkcolor = blue,
citecolor = blue,
filecolor = blue,
menucolor = blue,
urlcolor = blue,
backref = page]{hyperref}

\renewcommand*{\backrefalt}[4]{%
	\ifcase #1 (Not cited.)%
	\or        (Cited on page~#2.)%
	\else      (Cited on pages~#2.)%
	\fi}

\renewcommand{\epsilon}{\varepsilon}
\renewcommand{\phi}{\varphi}
\renewcommand{\ge}{\geqslant}
\renewcommand{\mod}[1]{\,\,\mathrm{mod}\,{#1}}

\newcommand{\bbZ}{\mathbb{Z}}
\newcommand{\bbQ}{\mathbb{Q}}
\newcommand{\bbR}{\mathbb{R}}

\newcommand{\bbF}{\mathbb{F}}
\newcommand{\bbP}{\mathbb{P}}

\newcommand{\EE}{\mathcal{E}}

\newcommand{\HH}{\mathcal{H}}

\newcommand{\KK}{\mathcal{K}}
\newcommand{\LL}{\mathcal{L}}

\newcommand{\PP}{\mathcal{P}}

\newcommand{\VV}{\mathcal{V}}

\newcommand{\rmO}{\mathrm{O}}
\DeclareMathOperator{\Aut}{Aut}
\DeclareMathOperator{\Gal}{Gal}

\DeclareMathOperator{\rk}{rk}

\DeclareMathOperator{\dvs}{div}

\DeclareMathOperator{\diag}{diag}
\DeclareMathOperator{\Fix}{Fix}

\DeclareMathOperator{\Bir}{Bir}
\DeclareMathOperator{\NS}{NS}
\DeclareMathOperator{\MBM}{MBM}
\DeclareMathOperator{\Mon}{Mon}
\newcommand{\Diff}{\mathcal{D}\hspace{-0.05em}i\hspace{-0.2em}f\hspace{-0.3em}f}
\newcommand{\Teich}{\mathcal{T}}
\newcommand{\MCG}{\mathcal{G}}
\newcommand{\BK}{\mathcal{BK}}
\newcommand{\st}{\enskip |\enskip}

\newcommand{\Lat}{R_{22}}
\newcommand{\Cham}{C_{22}}
\newcommand{\LK}{L_\mathrm{K3}}
\newcommand{\LOG}{L_\mathrm{OG10}}
\newcommand{\II}{I\!I}

\newtheorem{defn}{Definition}[section]
\newtheorem{prop}[defn]{Proposition}
\newtheorem{thm}[defn]{Theorem}
\newtheorem{lem}[defn]{Lemma}

{\theoremstyle{remark}
	\newtheorem{rem}[defn]{Remark}
	
}

\makeatletter
\@addtoreset{equation}{section}
\makeatother

\title[O'Grady's tenfolds with a reflective NS lattice of maximal rank]
{O'Grady's tenfolds with a reflective Néron--Severi lattice of maximal rank}
\author{Andrey Soldatenkov}
\address{State University of Campinas, Rua S\'ergio Buarque de Holanda 651, 13083-859, Cam\-pinas -- SP, Brazil}
\email{aosoldatenkov@gmail.com}
\date{\today}
\thanks{Partially supported by FAPESP grant 2024/23819-0}

\begin{document}

\begin{abstract}
	We prove that the reflective Lorentzian lattice of maximal possible rank 22 and
	discriminant 4 can be realized as the Néron--Severi lattice of a
	hyperkähler manifold of OG10 deformation type. We determine the Hodge MBM classes
	of this manifold, describe its movable cone and
	the group of birational automorphisms. We show that the manifold
	admits a finite albeit extremely large number of non-isomorphic
	birational mo\-dels, and the automorphism group of each model is generated by
	a single antisymplectic involution.
\end{abstract}

\maketitle

\tableofcontents

\section{Introduction}\label{sec:intro}

Integral lattices of Lorentzian signature $(1, n)$ play a prominent role in
algebraic geometry, because they arise as Néron--Severi lattices of
projective varieties. Among such lattices there is one particularly
interesting class, the reflective lattices. The latter are characterized by
the property that their orthogonal groups contain finite index subgroups
generated by reflections in the negative roots. It is
known from the works of Nikulin \cite{Ni2} and Vinberg \cite{Vi1} that
there exist only finitely many reflective Lorentzian lattices up to isomorphism
and rescaling. In fact, it was shown by Esselmann \cite{Es} that the maximal
possible rank of a reflective Lorentzian lattice is 22, and at least two reflective
lattices of this rank are known to exist. One of them, which we will denote
by $\Lat$, is the largest even sublattice
of the odd unimodular lattice $I_{1,21}$. It can alternatively be described
as $D_{20}(-1) \oplus U$, where $U$ is the hyperbolic plane and $D_{20}$ is
one of the standard root lattices of Lie theory.

It has been shown in \cite{DK} that $\Lat$ can be realized as the Néron--Severi
lattice of a supersingular K3 surface over an algebraically closed field of
characteristic two. Such a K3 surface cannot exist over a field of characteristic
zero, because the maximal possible rank of the Néron--Severi group in this case is 20.
On the other hand, in \cite{Vi2} Vinberg has described examples of complex projective K3 surfaces
that have reflective Néron--Severi lattices of rank 20 and discriminants 3 and 4.
Reflectivity of the lattices allows one to efficiently describe, for example,
the automorphism groups of the corresponding K3 surfaces, since the full orthogonal
group of the lattice in this case is generated by reflections up to finite index.
Vinberg therefore wrote that his construction gives ``the two most algebraic
K3 surfaces''.

One may wonder if there exists some analogue of Vinberg's
construction in characteristic zero involving $\Lat$, the reflective lattice
of the maximal possible rank and the minimal possible discriminant, see
Proposition \ref{prop:r22} below.
Our purpose is to show that such a construction, indeed, exists. We realize
$\Lat$ as the Néron--Severi lattice of a projective hyperkähler manifold that
can be described as a deformation of O'Grady's
10-dimensional desingularized moduli space of sheaves on a K3 surface \cite{OG}. One may
think that what we describe is ``the most algebraic hyperkähler manifold'' following
Vinberg's wording.

It would also be more accurate to say that what we get is not
a single hyperkähler manifold, but a class of its birational models. It turns out
that the number of non-isomorphic birational models of our manifold
is finite but extremely large, and this is in
contrast with the case of OG6-type manifolds, whose MBM classes were described in \cite{MR},
and that are known to have a single birational model up to isomorphism, see \cite{Li}.

Our main results are Theorem \ref{thm:main} claiming the existence of an OG10-type
manifold $M$ with $\NS(M)\simeq \Lat$, Theorem \ref{thm:mbm2} describing the MBM classes
of such manifolds, Theorem \ref{thm:bir} describing their birational automorphisms
and Theorem \ref{thm:auto} describing the biholomorphic automorphisms. Sections
\ref{sec:lattices} and \ref{sec:og10} contain the necessary background on Lorentzian
lattices and OG10-type hyperkähler manifolds. A reader familiar with these basics
should start from Section \ref{sec:emb}. Section \ref{sec:compute} contains some comments
about the computational framework that was used, and what further results one can get using it.

\subsection*{Acknowledgments} The author is grateful to Simone Billi and
Annalisa Grossi for useful comments.

\section{Background on lattices}\label{sec:lattices}

\subsection{General definitions} We refer to \cite{Ca} and \cite{CS} for a general
background on lattices. Here we recall the notions that will be used below.
An \emph{integral lattice} is a free abelian group $L$ of finite rank with a non-degenerate
integral symmetric bilinear form $(\,,)$. The lattice is \emph{even} if $(x,x)\in 2\bbZ$
for all $x\in L$. We write $L(k)$ for the lattice with the bilinear
form multiplied by an integer $k$. The \emph{dual} of $L$ is the (not necessarily integral)
lattice $L^*=\{x\in L\otimes\bbQ\st (x,L)\subset\bbZ\}$ with the bilinear form induced from $L\otimes \bbQ$.
The \emph{discriminant group} $A_L=L^*/L$ is finite and its
order equals the absolute value of the determinant of the Gram matrix of $L$
in an arbitrary basis. The order of $A_L$, denoted by $d(L)$,
is called the \emph{discriminant} of $L$ (note our unsigned
convention for this term that will be used throughout).
A lattice $L$ is \emph{unimodular} if $A_L = 0$.
The group $A_L$ is equipped with a bilinear \emph{discriminant form}
$b_L\colon A_L\times A_L\to \bbQ / \bbZ$ defined by $b_L(\bar{x}, \bar{y})= (x,y)\mod{\bbZ}$,
where $\bar{x}$ denotes the class of $x\in L^*$ modulo $L$.
When $L$ is even one analogously defines the quadratic form
$q_L\colon A_L\to\bbQ/2\bbZ$ by $q_L(\bar{x})= (x,x)\mod{2\bbZ}$.

In this paper we will mostly deal with even lattices. Writing
$A_L$ as the product of cyclic groups of orders $d_1 | d_2 | \ldots | d_k$,
we will represent the form $q_L$ by a $k\times k$-matrix $Q$, so that
$q_L(x) = x^t Q x\mod{2\bbZ}$ for an integral vector defining an element of $A_L$.
So, the diagonal entries of $Q$ are well-defined elements of $\bbQ/2\bbZ$
and the off-diagonal entries are in $\bbQ/\bbZ$.

For a non-zero vector $v\in L$ the \emph{divisibility} $\dvs_L(v)$ is the positive
generator of the ideal $(v,L)\subset\bbZ$. Note that $v/\dvs_L(v)$ is an element
of $L^*$, and $\dvs_L(v)$ is the greatest integer with this property.

Two lattices $L_1$ and $L_2$ are in the same \emph{genus} if
their quadratic forms have the same signature and $L_1\otimes\bbZ_p$
is isometric to $L_2\otimes\bbZ_p$ for all primes $p$. If $L_i$ are even, 
they are in the same genus if and only if they have the same signature
and isometric discriminant groups, see \cite[Corollary 1.9.4]{Ni1}.

We recall the definitions of a few standard lattices that will be used 
below. We denote by $U$ the hyperbolic plane with Gram matrix
$\bigl(\begin{smallmatrix}0&1\\1&0\end{smallmatrix}\bigr)$,
and by $I_{r,s}$ the odd unimodular lattice of signature $(r,s)$.
Denote by $e_i$, $i = 1,\ldots, r+s$ the orthonormal basis of $I_{r,s}$.

We denote by $A_n$, $D_n$, $E_n$ the standard positive definite root
lattices of Lie theory. For example, $A_2$ is the rank two lattice
with Gram matrix $\bigl(\begin{smallmatrix}2&-1\\-1&2\end{smallmatrix}\bigr)$
that can be described as the orthogonal complement of $e_1+e_2+e_3$
in the lattice $I_{3,0}$. The discriminant group of $A_2$ is isomorphic
to $\bbZ/3\bbZ$, and if we denote by $a$ its generator, then $q(a) = q(2a) = \frac{2}{3}\mod{2\bbZ}$.

As another example that will be used below, consider the lattice $D_{20}$.
It can be defined as $D_{20} =\{v\in I_{20, 0}\st (v, v) \equiv 0\mod 2\}$.
We have $A_{D_{20}}\simeq \bbZ/2\oplus \bbZ/2$ and
the discriminant form $q_{D_{20}}$ is represented by the matrix
$\bigl(\begin{smallmatrix}1&1/2\\1/2&1\end{smallmatrix}\bigr)$.
The lattice $D_{20}$ is spanned
by the \emph{simple roots} $r_1 = e_1 - e_2$, $r_2=e_2-e_3, \ldots, r_{19} = e_{19}-e_{20}$,
$r_{20} = e_{19} + e_{20}$ that generate the $D_{20}$ root system.

For $r, s \ge 1$ with $r - s \equiv 0 \mod 8$ we use the standard notation
$\II_{r,s}$ for the unique even unimodular lattice of signature $(r,s)$.

\subsection{Lorentzian lattices and reflections.} We refer to
\cite{Be}, \cite{Bo1}, \cite{Bo2} and \cite{SW} for details on Lorentzian lattices.
We recall that a lattice $L$ is called \emph{Lorentzian} if its signature is $(1,n)$ with $n > 0$.
The set of positive elements $L^+ = \{x\in L\otimes\bbR:(x,x)>0\}$ of a Lorentzian lattice $L$
consists of two connected components. We will fix one of them, denote it
by $\PP_L$ and call it the \emph{positive cone} of $L$. We will denote by
$O^+(L)$ the subgroup of isometries of $L$ preserving $\PP_L$.

A primitive vector $r\in L$ with $(r,r)<0$ is called a \emph{root} if the
reflection $s_r\in \Aut(L\otimes \bbQ)$,
$$
s_r(x)=x-\frac{2(r,x)}{(r,r)}r
$$ preserves $L$,
in other words if $(r,r)$ divides $2\dvs_L(r)$. Note that our convention
is to consider only the negative roots of a Lorentzian lattice.
The reflections in such roots belong to $O^+(L)$ and generate the \emph{Weyl group}
$W(L)\subset O^+(L)$.

The orthogonal complements to the roots divide the positive cone $\PP_L$
into open \emph{Weyl chambers} with locally polyhedral boundaries. The closure of any
of the chambers is the fundamental domain for the action of $W(L)$ on $\PP_L$.
We fix one of the chambers and denote it by $C_L$.
The \emph{walls} of $C_L$ are the orthogonal complements to the \emph{simple roots}, and we have
$$
O^+(L)=W(L)\rtimes\Aut(C_L),\qquad \Aut(C_L)=\{g\in O^+(L): g\,C_L=C_L\}.
$$

The lattice $L$ is \emph{reflective} if $C_L$ has finitely many walls or, equivalently,
if the projectivisation of $C_L$ is a finite volume polytope in the hyperbolic space $\HH^n$.
Such a polytope need not be bounded in $\HH^n$, it may have some vertices at
the ideal boundary that are called \emph{cusps}.
A cusp is spanned by a primitive isotropic vector $e\in L$. The walls through a cusp 
form an affine Coxeter diagram of rank $n-1$.

Below we will use the following result of Nikulin that gives a sufficient
condition for a Lorentzian lattice to be unique in its genus.

\begin{thm}[Theorem 1.14.2 in \cite{Ni1}]\label{thm:genus}
An even indefinite lattice $L$ with $\rk(L)\ge l(A_L)+2$,
where $l(A_L)$ is the minimal number of generators of $A_L$,
is unique in its genus, and the natural homomorphism $O(L)\to O(A_L, q_L)$ is surjective.
\end{thm}

The above theorem applies, in particular, to the lattices of the form $L = N \oplus U$,
where $N$ is a positive- or negative-definite even lattice, since in this case $A_L\simeq A_N$
and we always have $l(A_N) \le \rk (N)$.

%Lorentzian lattices that we consider below are often of the form $L = \Lambda \oplus U$,
%where $\Lambda$ is a negative-definite lattice of positive rank. We recall the
%following fact: the genus of a Lorentzian lattice $L$ of the above shape contains
%unique isomorphism class. This fact follows from a theorem of Eichler \cite[Chapter 11, Theorem 1.4]{Ca}
%claiming that the spinor genus of an indefinite lattice of rank at least three
%contains unique isomorphism class, and an explicit computation showing that the
%summand $U$ forces the spinor genus of $L$ to coincide with its genus, see \cite[Chapter 11, Section 3]{Ca}.

\subsection{Reflective Lorentzian lattices of rank 22} Borcherds has shown in
\cite{Bo1} that the even sublattice of $I_{1,21}$ is reflective. This lattice,
that we will denote by $\Lat$, is isomorphic to $D_{20}(-1)\oplus U$, as
one can see by verifying that both lattices are in the same genus.
The discriminant group of $\Lat$ will be denoted by $A_R \simeq \bbZ/2 \oplus \bbZ/2$,
the quadratic form on $A_R$ being the same as for the $D_{20}$ lattice described above.

Esselmann has shown \cite{Es} that 22 is the maximal possible rank of a reflective
Lorentzian lattice. Apart from $\Lat$ there is at least one other reflective
lattice of this rank, namely the 2-dual of $\Lat$. It can be described as
$\Lat' = (\Lat^*\cap 2^{-1}\Lat)(2)$, and its reflectivity follows from general
considerations on $p$-duality, see \cite[page 281]{SW} for an explanation of
this. Allcock claims citing \cite{Es} in the introduction to \cite{Al1} that $\Lat$ and $\Lat'$
are the only reflective Lorentzian lattices of rank 22, up to rescaling the Gram matrix.
We were not able to verify
this claim, for it does not follow directly from \cite{Es}. What we can prove
is the following characterization of $\Lat$.

\begin{prop}\label{prop:r22}
Let $L$ be a reflective Lorentzian lattice of rank $22$ such that 
the discriminant of $L$ is minimal among all such lattices. Then $L\simeq \Lat$.
\end{prop}
\begin{proof}
The proof follows from the considerations presented on page 281 of \cite{SW}.
We sketch it for completeness, referring to loc.~cit. for explanations
of the terminology.

First we note that $L$ is square-free.
If it were not, then for some prime $p$ the $p$-part of $A_L$
would have exponent divisible by $p^2$.
Then we could replace $L$ by its integral overlattice
$L' = L+p^{-1}(L\cap p^2L^*)$.
Under this operation $\rmO(L)\subset\rmO(L')$, so $L'$ stays reflective,
and the discriminant of $L'$ decreases, contradicting its minimality.

Next we note that $L$ is strongly square-free.
Otherwise for some prime $p$ the $p$-rank of $A_L$ would be equal to $k>11$.
Replacing $L$ by its $p$-dual, we would get a reflective lattice
with the $p$-rank of the discriminant group equal to $22-k < k$,
contradicting the minimality of the discriminant.

Finally, by the proof of \cite[Theorem 1]{Es} (see \cite[\S6, Fall~1--8]{Es},
in particular Fall 8 on page 142), the only genus of strongly square-free
reflective Lorentzian lattices of rank $22$ is the genus
of $D_{20}(-1) \oplus U\simeq \Lat$ (note that Esselmann uses the convention
that a Lorentzian lattice has signature $(n, 1)$, as opposed to
our convention $(1, n)$; this changes the sign of the $D_{20}$ summand).
This genus contains a single isomorphism class as follows from Theorem \ref{thm:genus},
so $L\simeq \Lat$.
\end{proof}

As a final remark, we note that the lattice $\Lat'$ cannot be the Néron--Severi
lattice of an OG10-type manifold, because the $2$-rank of its discriminant group
equals $20$, and this is strictly greater than the rank of the orthogonal
complement that $\Lat'$ would have in the second cohomology of such a manifold.
This is not possible, because, as we recall below, the second cohomology
lattice of an OG10-type manifold has odd discriminant. We will therefore focus on the lattice $\Lat$.

\section{O'Grady's tenfolds and their cohomology}\label{sec:og10}

We will deal with compact hyperkähler manifolds (also known as irreducible holomorphic
symplectic manifolds) of OG10 deformation type, see \cite{Hu} for the general background
information and \cite{MO} for the relevant information about the OG10 deformation type.
We will denote the underlying $C^\infty$-manifold by $X$. We have $\dim_\bbR X = 20$
and $b_2(X) = 24$. For a complex structure $I$ on $X$ we denote by $(X, I)$
the corresponding complex manifold. We say that $I$ is of hyperkähler type,
or that $(X, I)$ is hyperkähler, if $I$ admits a hyperkähler metric. Equivalently,
$I$ is of hyperkähler type if $I$ admits a Kähler metric and the canonical bundle
of $(X, I)$ is trivial, see \cite[Proposition 3.1]{So}. When it is not necessary
to specify the complex structure explicitly, we will simply write that $M$ is
an OG10-type manifold, meaning that $M=(X, I)$ for some complex structure $I$
of hyperkähler type that can be obtained by deforming the complex structure
of O'Grady's desingularized moduli space from \cite{OG}.

The Beauville--Bogomolov--Fujiki (BBF) form on $H^2(X, \bbZ)$ will be denoted by $q$,
see \cite[section 2]{So} for the background. We assume that the form $q$ is normalized,
i.e. integral and indivisible. Under this condition, it is known from \cite[Theorem 3.0.11]{Ra}
that the lattice $H^2(X, \bbZ)$ is isomorphic to $\LK\oplus A_2(-1)$, where
$\LK = U^{\oplus 3}\oplus E_8(-1)^{\oplus 2}$ is the second cohomology of a K3 surface
with the intersection pairing. We will therefore use the notation
\begin{equation}\label{eqn:OG10}
	\LOG = U^{\oplus 3}\oplus E_8(-1)^{\oplus 2} \oplus A_2(-1)
\end{equation}
for the integral second cohomology of an OG10-type manifold. When $M = (X, I)$ is an OG10-type
manifold, we will denote by $H^2(M, \bbZ)$ the integral Hodge structure induced
by the complex structure $I$ on the lattice $\LOG$.

We recall from \cite{V1} that the Teichmüller space of $X$ is the
quotient of the space of all complex structures of hyperkähler type
on $X$ by the action of the group $\Diff^\circ(X)$ of diffeomorphisms
isotopic to the identity. The Teichmüller space will be denoted
by $\Teich(X)$. This space is endowed with a natural complex structure
and with an action of the
mapping class group $\MCG(X) = \Diff(X)/ \Diff^\circ(X)$.
The connected component of $\Teich(X)$ that contains the manifold
constructed by O'Grady in \cite{OG} will be denoted by $\Teich^\circ(X)$.
The subgroup of $\MCG(X)$ stabilizing this component will
be denoted by $\MCG^\circ(X)$.

The action of diffeomorphisms on the cohomology defines the natural representation
$$
\rho\colon \MCG^\circ(X) \to \rmO(H^2(X, \bbZ), q) \simeq \rmO(\LOG).
$$
We will denote the image of $\rho$ by $\Mon(X)$ and call it the monodromy group of
the OG10-type manifolds. We will denote by $\rmO^+(\LOG)$ the kernel of the spinor norm
homomorphism. The subgroup $\rmO^+(\LOG)$ has index two
in $\rmO(\LOG)$. One may equivalently say that this subgroup consists of the elements
that preserve the orientation of the positive three-dimensional subspaces
in the quadratic vector space $\LOG\otimes \bbR$, see \cite[Section 4]{Ma}
for an explanation of this. The following result is important for our discussion.

\begin{thm}[\cite{On}, Theorem 5.4]\label{thm:mon}
We have $\Mon(X) = \rmO^+(\LOG)$.
\end{thm}

Recall from \cite{AV1} and \cite{AV3} that the structure of the Kähler cone, and hence the
birational geometry of a hyperkähler manifold $M$ is governed by a collection
of degree two primitive cohomology classes called \emph{MBM classes}. In the case of K3 surfaces
those are just the elements of square $-2$ in $\LK$. Every MBM class is proportional
to the fundamental class of a rational curve on some deformation $M'$ of $M$.
That rational curve sweeps out a uniruled subvariety in $M'$ called MBM locus.
If the MBM locus is a divisor, the corresponding MBM class is called divisorial,
otherwise it is called non-divisorial. It is known from \cite{Ma} that divisorial
MBM classes are negative roots of $H^2(X, \bbZ)$. The collection of MBM classes depends
only on the choice of the connected component $\Teich^\circ(X)$ of the Teichmüller
space and this collection is $\MCG^\circ(X)$-invariant. In the case of OG10 deformation
type we have the following characterization of the MBM classes.

\begin{thm}[\cite{MO}, Proposition 5.4]\label{thm:mbm}
An element $v\in \LOG$ is an MBM class for the OG10 deformation type if and
only if one of the following conditions is satisfied:
\begin{enumerate}
	\item $v^2 = -2$ and $\dvs(v) = 1$.
	\item $v^2 = -6$ and $\dvs(v) = 3$.
	\item $v^2 = -4$ and $\dvs(v) = 1$.
	\item $v^2 = -24$ and $\dvs(v) = 3$.
\end{enumerate}
In the first two cases the MBM class is divisorial, and in the last two cases
it is non-divisorial.
\end{thm}

\begin{rem}
The paper \cite{MO} and some other sources adopt the unfortunate terminology
of a ``wall divisor'' when referring to the MBM classes. In fact,
for a non-divisorial MBM class there is no way to associate any
geometrically meaningful divisor to it. The relevant geometric object
in this case is the MBM locus, which is a subvariety of codimension
at least two. The confusing phrase ``wall divisor'' should therefore be avoided.
\end{rem}

We recall the definitions of various cones in $H^{1,1}(M, \bbR) \subset \LOG\otimes \bbR$
for an OG10-type manifold $M$. The connected component of
the cone $\LOG^+\cap H^{1,1}(M, \bbR) \subset \LOG\otimes \bbR$
containing the Kähler classes of $M$ will be denoted by $\PP_M$ and called
the \emph{positive cone} of $M$. The set of MBM classes of Hodge type $(1, 1)$, or
briefly the \emph{Hodge MBM classes} of $M$ will be denoted by $\MBM^{1,1}(M)$.
It contains the subset of divisorial Hodge MBM classes $\MBM^{1,1}_{\mathrm{div}}(M)$.

For any $v\in \MBM^{1,1}(M)$ the orthogonal complement of $v$ defines
a hyperplane in $\PP_M$. The collection of these hyperplanes is
locally finite in $\PP_M$, and its complement
in $\PP_M$ is the union of open \emph{Kähler-type chambers}. The Kähler
cone of $M$ is one of those chambers, denoted by $\KK_M$.

For any bimeromorphic map $f\colon M\dashrightarrow M'$ to another OG10-type
manifold $M'$ we have $f^*\in \rmO^+(\LOG)$. The union of $f^*(\KK_{M'})$ over
all such maps is a (non-convex) open \emph{birational Kähler cone} of $M$,
denoted by $\BK_{M}$. This cone is the union of some of the Kähler-type chambers
of $\PP_M$. The interior of the closure of $\BK_M$ in $H^{1,1}(M, \bbR)$
is an open subcone of $\PP_M$ called the \emph{fundamental exceptional chamber}
of $M$, following the terminology of \cite{Ma}. This cone will be denoted
by $\EE_M$. Recall that the vectors $v\in \MBM^{1,1}_{\mathrm{div}}(M)$
are roots of $\LOG$. The cone $\EE_M$ is the fundamental domain for the group
generated by reflections in these roots acting on $\PP_M$.

\begin{thm}[Hodge-theoretic Torelli for the OG10 type, \cite{Ma}, \cite{On}]\label{thm:torelli}
Two OG10-type ma\-nifolds $M_1$ and $M_2$ are bimeromorphic
if and only if there exists $g\in \rmO^+(\LOG)$ that induces
a Hodge isometry $g\colon H^2(M_2, \bbZ)\to H^2(M_1, \bbZ)$.
Given $g\in \rmO^+(\LOG)$ that induces a Hodge isometry
$g\colon H^2(M_2, \bbZ)\to H^2(M_1, \bbZ)$ we have the following statements.
\begin{enumerate}
	\item There exists a bimeromorphic map $f\colon M_1\dashrightarrow M_2$
	with $f^* = g$ if and only if $g(\EE_{M_2}) = \EE_{M_1}$.
	\item There exists a biholomorphic map $f\colon M_1\to M_2$
	with $f^* = g$ if and only if $g(\KK_{M_2}) = \KK_{M_1}$.
\end{enumerate}
\end{thm}
\begin{proof}
Apply \cite[Theorem 1.3 and Theorem 6.18]{Ma} using Theorem \ref{thm:mon}.
\end{proof}

Recall that the Néron--Severi lattice of $M$ is $\NS(M) = H^{1,1}(M, \bbR)\cap \LOG$.
The intersection of $\NS(M)\otimes \bbR$ with $\KK_M$ is the \emph{ample cone} of $M$.
The intersection of $\NS(M)\otimes \bbR$ with $\EE_M$ is the interior
of the \emph{movable cone} of $M$.

Finally, we recall the following result that allows one to describe
the groups $\Aut(M)$ and $\Bir(M)$ for an OG10-type manifold $M$
as subgroups of $\rmO^+(\LOG)$.

\begin{thm}[\cite{MW}, Theorem 2.1]\label{thm:inj}
Let $M$ be an OG10-type manifold. Then the natural representations
$$
\nu\colon \Aut(M)\to \rmO^+(\LOG)\quad \mbox{and}\quad \mu\colon\Bir(M)\to \rmO^+(\LOG)
$$
are injective.
\end{thm}
\begin{proof}
For $\nu$ this is stated in \cite[Theorem 2.1]{MW}. For $\mu$ note that
any $f\in \ker(\mu)$ is a biholomorphic automorphism, because acting trivially on
$H^2$ it preserves the Kähler cone of $M$, hence $f\in \ker(\nu)$.
\end{proof}

\section{$\Lat$ as the Néron--Severi lattice}\label{sec:emb}

\subsection{The embedding} Here we will show that there exists
a primitive embedding of $\Lat$ into $\LOG$, therefore by the
surjectivity part of the global Torelli theorem, see \cite[Proposition 25.12]{Hu},
$\Lat$ is the Néron--Severi lattice of an OG10-type manifold.

\begin{lem}\label{lem:disc}
Assume that $L\subset \LOG$ is a primitive sublattice with $d(L)=4$.
Then $d(L^\perp) = 12$.
\end{lem}
\begin{proof}
By \cite[Satz 14.5]{Kn} we have the following relation
between the discriminants:
$$
d(\LOG)d(L) = c^2 d(L^\perp),
$$
where $c$ is an integer dividing $d(\LOG)$. It follows from
(\ref{eqn:OG10}) that $d(\LOG) = d(A_2) = 3$, hence $c=1$ or $c=3$.
The latter is not possible, because
$3^2$ does not divide $3\cdot4$. We conclude that
$c = 1$ and $d(L^\perp) = 12$.
\end{proof}

\begin{prop}\label{prop:emb}
There exists a primitive sublattice
$$
\Lat \subset \LOG.
$$
This sublattice is unique up to the action of $\rmO(\LOG)$ and
we have $\Lat^\perp \simeq A_2(2)$.
\end{prop}

\begin{proof}
Constructing a primitive embedding of $\Lat$ into $\LOG$ with orthogonal
complement $T$ is the same thing as constructing an overlattice
of $\Lat\oplus T$ isomorphic to $\LOG$ that contains both summands
as primitive sublattices.

It is clear that $T$ should be an even positive-definite binary lattice,
and from Lemma \ref{lem:disc} we know that $d(T)=12$.
Denote the discriminant groups of $R_{22}$ and $T$ by $A_R$, respectively $A_T$.
An even overlattice
$R_{22}\oplus T\subset L$ is determined by a \emph{glue subgroup} $H\subset A_R\oplus A_T$,
that is a subgroup isotropic with respect to the quadratic discriminant form,
see e.g. \cite[Propositions 1.4.1, 1.5.1]{Ni1}.
Both $R_{22}$ and $T$ are primitive in the overlattice $L$ if and only if
$H$ maps injectively both to $A_R$ and $A_T$. Moreover,
$A_L\simeq H^\perp / H$, and therefore $|A_R\oplus A_T| = |H|^2 |A_L|$.
Since we are looking for overlattices $L\simeq \LOG$, the latter equality
implies that we should consider glue subgroups $H$ of order 4.
Since $|A_R| = 4$, we conclude that $H$ has to be the graph of a morphism
of abelian groups $h\colon A_R \to A_T$ such that $h^*(q_T) = -q_R$. 

There are finitely many even positive-definite binary lattices of a given
discriminant and it is easy to enumerate them, see e.g.
\cite[Section 3 of Chapter 15]{CS}. We find only two candidates for $T$:
the lattice $T_1$ with diagonal Gram matrix $\diag(2, 6)$, and
the lattice $T_2\simeq A_2(2)$.

The quadratic form on $A_R\simeq \bbZ/2\oplus \bbZ/2$ is given by the matrix $q_R = \bigl(\begin{smallmatrix}1&1/2\\1/2&1\end{smallmatrix}\bigr)$. We have
$A_{T_1} \simeq \bbZ/2\oplus \bbZ/6$ and $q_{T_1} = \diag(1/2, 1/6)$. There
are no maps $h\colon A_R \to A_{T_1}$ with $h^*(q_{T_1}) = -q_R$, hence
the lattice $T_1$ is excluded.

For the lattice $T_2$ we have $A_{T_2} = \bbZ/2 \oplus \bbZ/6$ with the form
$q_{T_2} = \bigl(\begin{smallmatrix}1&1/2\\1/2&1/3\end{smallmatrix}\bigr)$
and $h = \diag(1, 3)$ defines an isomorphism
of $A_R$ onto the 2-torsion of $A_{T_2}$. The graph of $h$
is a glue subgroup $H$. The overlattice $L$ defined by $H$ has
$A_L\simeq H^\perp/H$, and one checks that the latter group is isomorphic
to the 3-torsion of $A_{T_2}$, that is to $\bbZ/3$ with the quadratic form $q_L = (4/3)$. This coincides with
$A_{\LOG}$, so by \cite[Corollary 1.9.4]{Ni1} the lattices $L$ and
$\LOG$ are in the same genus, and by Theorem \ref{thm:genus} they are
isomorphic.

We therefore have at least one embedding as claimed. To prove uniqueness,
we can list all glue subgroups that give the desired embedding, and note
that there are 6 such subgroups, all of them obtained from $H$ by the
action of $\rmO(A_R)$. The latter group is isomorphic to $S_3$ acting
on $A_R$ by permutations of non-zero elements. By Theorem \ref{thm:genus}
any element $g\in \rmO(A_R)$ can be lifted to $\rmO(\Lat)$, and this defines
an isomorphism between the overlattice $L$ with the glue subgroup $H$ and the overlattice with the
glue subgroup $g(H)$. This gives uniqueness of the sublattice up to the action of $\rmO(\LOG)$.
\end{proof}

From now on we will denote by $T$ the lattice $A_2(2)$. It will be the transcendental
lattice of our OG10-type manifold. Denote by $A_T[2]\simeq (\bbZ/2)^2$
the 2-torsion of $A_T$. Note that $\rmO(T)$ is the dihedral group of order 12.
One verifies that the rotations of $T$ act on $A_T[2]$ by even permutations
of the non-zero elements, reflections act as transpositions, and the kernel
of $\rmO(T)\to \rmO(A_T[2])$ is $\{\pm 1\}$.

The proof of Proposition \ref{prop:emb} shows that constructing a primitive
embedding $\Lat\oplus T \subset \LOG$ amounts to choosing an isomorphism
between $A_R$ and $A_T[2]$.

\begin{lem}\label{lem:isometry}
Assume that $\Lat\oplus T \subset \LOG$ is a primitive lattice embedding,
where $T= A_2(2)$.
An isometry $g\oplus h$ of $\Lat\oplus T$ extends to an isometry of $\LOG$
if and only if $g$ and $h$ induce the same permutation of $A_R\simeq A_T[2]$.
In particular, any element $h\in \rmO(T)$ extends to an isometry of $\LOG$.
\end{lem}

\begin{proof}
The embedding $\Lat\oplus T \subset \LOG$ is defined by a glue subgroup
$H\subset A_R\oplus A_T$ that is the graph of an isomorphism $A_R\simeq A_T[2]$,
as in the proof of Proposition \ref{prop:emb}. The given isometry $g\oplus h$
extends to the overlattice if and only if it preserves the glue subgroup,
hence the first claim of the lemma. The second claim follows from the fact
that $\rmO(\Lat)\to \rmO(A_R)$ is surjective according to Theorem \ref{thm:genus}.
\end{proof}

\begin{thm}\label{thm:main}
There exists a projective manifold $M$ of OG10 deformation type with $\NS(M)\simeq \Lat$,
unique up to birational isomorphism.
\end{thm}

\begin{proof}
Existence of $M$ follows from Proposition \ref{prop:emb} and the surjectivity
part of the global Torelli theorem, see \cite[Proposition 25.12]{Hu}. Projectivity of $M$ follows from
the fact that $\Lat$ contains positive vectors, see \cite[Proposition 26.13]{Hu}. As for the uniqueness, assume
that $M'$ is another such manifold. Then by Proposition \ref{prop:emb} there exists
$g\in\rmO(\LOG)$ such that $g(T(M)) = T(M')$, where $T(M), T(M')\subset \LOG$ are the
transcendental lattices. The Hodge structure on $T(M)$ and $T(M')$ is uniquely determined
by the orientation of the corresponding real subspaces of $\LOG\otimes \bbR$.
If $g$ reverses the orientation, one can compose it with an element of $\rmO(\LOG)$
that induces a reflection on $T(M')$; such elements exist by Lemma \ref{lem:isometry}.
So we may assume that $g$ induces a Hodge isometry $H^2(M, \bbZ) \to H^2(M',\bbZ)$.
Composing $g$ with multiplication by $-1$ if necessary, we may assume that $g\in\rmO^+(\LOG)$.
Then we conclude by applying Theorem \ref{thm:torelli}.
\end{proof}

\subsection{The MBM classes}

We will use the following statement, presumably well known to the specialists.

\begin{lem}\label{lem:genus}
Assume that $L$ is an even lattice and $u, v\in L$ are two primitive non-isotropic
vectors. Denote by $u'$ and $v'$ the images of $u/\dvs(u)$ and $v/\dvs(v)$ in $A_L$.
Assume that $(u,u) = (v,v)$ and that $u'$ and $v'$ are in the same $\rmO(L)$-orbit in $A_L$.
Then $u^\perp$ and $v^\perp$ are in the same genus.
\end{lem}

\begin{proof}
Acting on $v$ by an element of $\rmO(L)$, we may assume that $u'=v'$.
Embed $L$ into the lattice $\widetilde{L} = L\oplus U^2$. Then by
Eichler's criterion there exists $g\in \rmO(\widetilde{L})$ such
that $g(u) = v$, see e.g. \cite[Proposition 3.3(i)]{GHS}. It follows
that $u^\perp \oplus U^2 \simeq v^\perp \oplus U^2$. The latter implies
that $u^\perp$ and $v^\perp$ are in the same genus.
\end{proof}

\begin{thm}\label{thm:mbm2}
Let $M$ be an OG10-type manifold with $\NS(M)\simeq \Lat$. The Hodge
MBM classes of $M$ are exactly the vectors of square $-2$ and $-4$ in $\Lat$.
They form three $\rmO(\Lat)$-orbits consisting of the following vectors:
\begin{enumerate}
	\item Roots $v\in \Lat$ with $(v,v)=-2$. They have $\dvs_{\Lat}(v) = 1$.
	\item Roots $v\in \Lat$ with $(v,v)=-4$. They have $\dvs_{\Lat}(v) = 2$.
	\item Vectors $v\in \Lat$ with $(v,v)=-4$ and $\dvs_{\Lat}(v) = 1$.
\end{enumerate}
\end{thm}

\begin{proof}
The divisibility of any primitive vector in $\Lat$ is either $1$ or $2$, because it has
to divide the exponent of $A_R\simeq (\bbZ/2)^2$. The discriminant of $\LOG$ is odd
and $\dvs_{\LOG}(v)$ divides $\dvs_{\Lat}(v)$ for any primitive vector $v\in \Lat$,
so $v$ has divisibility $1$ in $\LOG$. It follows from
Theorem \ref{thm:mbm} that a primitive vector $v\in \Lat$ is an MBM class of $M$ if
and only if $(v,v) \in \{-2, -4\}$. Note that any vector of square $-2$ or $-4$ is
automatically primitive, because $\Lat$ is even. Also note that $\Lat$ contains
only $(-2)$-roots and $(-4)$-roots, since the exponent of $A_R$ is $2$ and
hence the square of the root must divide $4$.

A $(-2)$-root $v$ has $\dvs_{\Lat}(v) = 1$,
because if it were equal to $2$, we would have $q_R(v / 2) = -1/2$,
but $q_R$ takes only the values $0, 1\mod 2\bbZ$. A $(-4)$-root $v$ must have
$\dvs_{\Lat}(v) = 2$, as follows from the definition of a root.

To prove that $(-2)$- and $(-4)$-vectors in $\Lat$ form three $\rmO(\Lat)$-orbits,
we first find representatives of each orbit. Recall from the description of $D_{20}$
that we have an embedding $\Lat\subset I_{0,20}\oplus U$. If we denote by $e_1,\ldots,e_{20}$
the orthonormal basis of $I_{0,20}$ and by $h_1, h_2$ the standard basis of $U$ with $(h_i,h_i)=0$,
then $\Lat$ is spanned by $r_1 = e_1 - e_2,\ldots, r_{19} = e_{19} - e_{20},
r_{20} = e_{19} + e_{20}$ and $h_1, h_2$. Then $r_i$ are $(-2)$-roots, $r_{20} - r_{19} = 2e_{20}$ is
a $(-4)$-root and $z = h_1 - 2h_2$ is a primitive $(-4)$-vector of divisibility one.

The proof that the vectors of each of the three types form a single $\rmO(\Lat)$-orbit
goes along the same lines for all of the types. We will give the details for the third type.
Assume that $z'$ is a primitive $(-4)$-vector of divisibility one.
Denote by $N$ the sublattice $\bbZ z\simeq I_{0,1}(4)$.
Then by Lemma \ref{lem:genus}
the lattices $L = N^\perp \simeq D_{20}(-1)\oplus I_{1,0}(4)$
and $(z')^\perp$ are in the same genus. The lattice $L$ satisfies the assumptions of
Theorem \ref{thm:genus}, hence $(z')^\perp\simeq L$. It is therefore sufficient
to prove that up to the action of $\rmO(L)$ there is a unique
glue subgroup in $L \oplus N$ that gives $\Lat$ as the overlattice, see the
proof of Proposition \ref{prop:emb}. Then
$A_L \simeq (\bbZ/2)^2\oplus \bbZ/4$, $A_N \simeq \bbZ/4$ and the glue subgroup
$H\subset A_L\oplus A_N$ has to be of order $4$, since $|A_L\oplus A_N| = |H|^2|A_{\Lat}|$.
Therefore $H$ has to project isomorphically to $A_N$. Then $H$ is uniquely
determined by the choice of an element $x\in A_L$ of order $4$, and we must
have $q_L(x) = 1/4$ for $H$ to be isotropic. There are two such vectors: they are the
generators of the $\bbZ/4$ summand of $A_L$, and
they are permuted by the action of $\rmO(A_L)$. Since by Theorem \ref{thm:genus}
we have a surjection $\rmO(L) \to \rmO(A_L)$, the glue subgroups define embeddings
that are permuted by the action of the orthogonal group. This shows that all
$(-4)$-vectors of divisibility one are in the same orbit.

For a $(-2)$-root the orthogonal complement $L\simeq D_{20}(-1)\oplus I_{1,0}(2)$,
$A_L \simeq (\bbZ/2)^3$ and for a $(-4)$-root it is $L\simeq D_{19}(-1)\oplus U$,
$A_L\simeq \bbZ/4$. In both cases the glue subgroup should have order $2$;
the proof concludes analogously to the above.
\end{proof}

\section{Birational and biholomorphic automorphisms}\label{sec:bir}

\subsection{The Weyl chamber of $\Lat$}

The Weyl group $W(\Lat)$ has a fundamental Weyl chamber that will be
denoted by $\Cham$. It has a finite number of walls. One can describe
$\Cham$ by listing all the roots defining its walls using Vinberg's
algorithm or its more computationally efficient alternatives, e.g. a version of
the algorithm described in \cite{Al2}. As the first
step one chooses a base point in the positive cone of $\Lat$.
As in Section \ref{sec:lattices}, we use the embedding $\Lat\subset I_{0,20}\oplus U$,
the orthonormal basis $e_1,\ldots,e_{20}$ of $I_{0,20}$ and
the standard basis $h_1, h_2$ of $U$. For the base point we choose
$b = h_1 + h_2$, so that $(b,b) = 2$. Next one chooses a Weyl
chamber $C_{b^\perp}$ in the negative-definite lattice $b^\perp \simeq D_{20}(-1)\oplus I_{0,1}(2)$.
We fix the chamber defined by the simple roots
$r_1 = e_2-e_1,\ldots,r_{19} = e_{20} - e_{19}, r_{20} = -2e_{20}, r_{21} = h_2 - h_1$,
so that $C_{b^\perp} = \{x\in b^\perp\otimes \bbR\st (x, r_i) > 0\}$.
The algorithm then proceeds to list all the roots of positive
\emph{height}, i.e. positive product with $b$, that define the walls of $\Cham$.
There are $210$ walls in total.

Alternatively, one may use the approach of \cite{Bo1} and \cite{DK}
based on the embedding $\Lat\subset \Lambda(-1)\oplus U$, where
$\Lambda$ is the Leech lattice. One then describes the
walls of $\Cham$ using the Leech roots in $\Lambda(-1)\oplus U$.
Either approach allows one to compute the Coxeter diagram
and the automorphism group of $\Cham$ and observe that
it is intimately related to the geometry of the finite
projective plane $\bbP^2(\bbF_4)$. Various properties of
$\Cham$ have been described along these lines in \cite{DK},
but they are somewhat scattered over that paper.
We collect the statements that are relevant for us below.

A note on the terminology used in the following proposition.
By a \emph{hyperoval} in $\bbP^2(\bbF_4)$ we mean a set
of six points such that no three of them lie on the same
line. Given a hyperoval $H\subset \bbP^2(\bbF_4)$, its \emph{dual hyperoval}
consists of the six lines disjoint from $H$.
A \emph{polarity} is a bijection between points and
lines in $\bbP^2(\bbF_4)$ that preserves incidence between them.

\begin{prop}[\cite{DK}]\label{prop:chamber}
The following statements hold.
\begin{enumerate}
	\item The Weyl chamber $\Cham$ has $210$ walls, $42$ of them orthogonal
	to $(-2)$-roots and $168$ orthogonal to $(-4)$-roots.

	\item There exists a bijection between the set of $(-2)$-walls of $\Cham$
	and the set of points and lines in $\bbP^2(\bbF_4)$, splitting the walls
	into two subsets of $21$ walls each. The corresponding roots within each family are
	pairwise orthogonal, and for a pair of roots corresponding to a point and
	a line in $\bbP^2(\bbF_4)$ their product is $1$ if the point lies on the line,
	and $0$ otherwise.

	\item The $(-4)$-walls of $\Cham$ are in bijection with hyperovals in $\bbP^2(\bbF_4)$.
	A $(-4)$-root defining a wall has product $2$ with the $(-2)$-roots that make up the corresponding
	hyperoval and its dual, and product $0$ with the rest of the $(-2)$-roots.
	The products between distinct $(-4)$-roots defining the walls of $\Cham$ are the
	integers $\{2, 4, 6, 8\}$.
	
	\item $\Aut(\Cham)\simeq \mathrm{PSL}_3(\bbF_4)\rtimes \mathrm{D}_{12}$, where
	$\mathrm{D}_{12}$ is the dihedral group of order $12$. The group $\Aut(\Cham)$
	acts faithfully on the set of $(-2)$-walls as the full automorphism group
	of their intersection graph. The $\mathrm{D}_{12}$ factor can be described
	as the subgroup generated by the Frobenius involution $\mathrm{Fr}\in \Gal(\bbF_4/\bbF_2)$,
	a polarity exchanging points and lines of $\bbP^2(\bbF_4)$, and an element
	of order three from $\mathrm{PGL}_3(\bbF_4)$ not contained in $\mathrm{PSL}_3(\bbF_4)$.
\end{enumerate}
\end{prop}

\begin{rem}\label{rem:roots}
It follows from part (2) of the above proposition that the $(-2)$-roots defining the
walls of $\Cham$ span $\Lat\otimes \bbQ$. Indeed, if $\rho_1,\ldots,\rho_{21}$ denote the roots
corresponding to the points of $\bbP^2(\bbF_4)$, then $\rho_i$ span a negative definite
subspace of dimension $21$ in $\Lat\otimes \bbQ$. If a $(-2)$-root $\lambda$
corresponding to a line in $\bbP^2(\bbF_4)$
were contained in that subspace, we would get $\lambda = -\frac{1}{2}\sum_{j\in\ell} \rho_j$,
where $\ell\subset \{1,\ldots,21\}$ is the subset corresponding to the $5$ points
on the line. This would imply that $(\lambda, \lambda) = -5/2$, a contradiction.
\end{rem}

\subsection{Birational automorphisms}

To determine the group of birational automorphisms of the manifold $M$ from
Theorem \ref{thm:main}, we first describe the Hodge monodromy group
of $M$, that is the subgroup $\Mon^{H}(M)\subset \Mon(M)$ that preserves the
Hodge decomposition on $H^2(M, \bbZ)$. In terms of the lattices, we
have a primitive embedding $\Lat\oplus T\subset \LOG$, where $T\simeq A_2(2)$,
and by Theorem \ref{thm:mon} we have $\Mon(M) = \rmO^+(\LOG)$. The subgroup
$\Mon^H(M)$ consists of isometries that preserve the summands of $\Lat\oplus T$
and the orientation of $T$. We denote by $A_R$ the discriminant group of $\Lat$.

\begin{prop}\label{prop:hodge}
We have $\Mon^H(M) = \Gamma\times \langle\iota\rangle$ where
$$
\Gamma \simeq \{g\in \rmO^+(\Lat)\st g\mbox{ acts on }A_R\mbox{ by an even permutation}\},
$$
and $\iota$ is the isometry of $\LOG$ that acts as $\mathrm{id}_{\Lat}\oplus (-\mathrm{id}_T)$
on $\Lat\oplus T$.
\end{prop}

\begin{proof}
We use the description of $\rmO(\LOG)$ given in Lemma \ref{lem:isometry}:
an isometry $g\oplus h$ of $\Lat\oplus T$ lifts to an isometry of $\LOG$
if and only if $g$ and $h$ induce the same permutation of the elements of $A_R\simeq A_T[2]$.
For $g\oplus h$ to induce a Hodge isometry contained in $\rmO^+(\LOG)$,
$h$ has to be orientation-preserving, hence $g$ has to be contained in $\rmO^+(\Lat)$.
An orientation-preserving $h$ has to be contained in the
cyclic group $\bbZ/3\times \bbZ/2$ of rotations of $T$. The factor $\bbZ/2$ 
acts trivially on $A_T[2]$ and induces the isometry $\iota$ from the statement.
The factor $\bbZ/3$ acts by even permutations. Therefore the group $\Gamma$ from
the statement embeds into $\Mon^H(M)$ and we get the claimed description.
\end{proof}

Next we describe the movable cone and the group of birational automorphisms
of a manifold $M$ from Theorem \ref{thm:main}.
Here we use the terminology of Markman \cite[Definition 6.21]{Ma} that
the \emph{movable cone} of $M$ is the convex cone in $\NS(M)\otimes \bbR$
spanned by the classes of movable line bundles, i.e. the line bundles with
full linear systems having base locus of codimension $\ge 2$.

We can find $g\in W(\Lat)$
such that we have the inclusions $\KK_M\subset g(\Cham)\subset\EE_M$.
Let $C_M = g(\Cham)$. The closure of $\EE_M$
in the positive cone $\PP_M$ is the fundamental domain for the action of the group generated
by reflections in the divisorial Hodge MBM classes. It follows from Theorem \ref{thm:mbm}
and Theorem \ref{thm:mbm2} that these classes are exactly the $(-2)$-roots
of $\NS(M) \simeq \Lat$. Let us denote the subgroup generated by reflections
in \emph{all} the $(-2)$-roots by $W_2\subset W(\Lat)$, and the
group generated by reflections in the $(-4)$-roots
\emph{defining the walls of} $C_M$ by $W_4\subset W(\Lat)$.

Below we will denote by $\overline{\EE_M}$ the union of
the closure of $\EE_M$ in $\PP_M$ and the rational isotropic rays
corresponding to the $W_4$-translates of the cusps of $C_M$.
Analogously, $\overline{C_M}$ will be the union of the closure
of $C_M$ in $\PP_M$ and the rays that define the cusps of $C_M$.

\begin{thm}\label{thm:bir}
Let $M$ be a manifold of OG10 deformation type with $\NS(M)\simeq \Lat$.
The movable cone of $M$ is
$$
\mathrm{Mov}(M) = \overline{\EE_M} = \bigcup\limits_{g\in W_4} g(\overline{C_M}),
$$
where $C_M$ is the $W(\Lat)$-translate of $\Cham$ containing the Kähler cone of $M$.
We have
\begin{eqnarray}
	\rmO^+(\Lat) &=& W_2\rtimes \Aut(\EE_M),\nonumber\\
	\Aut(\EE_M) &=& W_4\rtimes \Aut(C_M),\nonumber\\
	\Bir(M) &=& \Gamma_0 \times \langle\iota\rangle\nonumber
\end{eqnarray}
where $\Gamma_0 = \Gamma\cap \Aut(\EE_M)$ with $\Gamma$ and $\iota$
defined in Proposition \ref{prop:hodge}. The group $\Gamma_0$ is infinite and has
index 2 in $\Aut(\EE_M)$.
\end{thm}

\begin{proof}
We start by applying \cite[Proposition 1.2]{Vi2} to the group $W(\Lat)$.
The walls of its fundamental domain are divided into two subsets according
to the square of the roots defining the walls, see part (1) of Proposition \ref{prop:chamber}.
The normal closure in $W(\Lat)$ of the subgroup generated by reflections in
the $(-2)$-roots defining the walls of $C_M$ is the group $W_2$. The group
generated by reflections in the $(-4)$-roots defining the walls of $C_M$ is $W_4$.
The products between $(-2)$- and $(-4)$-roots are either $0$ or $2$ by part (3) of
Proposition \ref{prop:chamber}, hence the angle between the corresponding
walls is either $\pi/2$ or $\pi/4$. Applying \cite[Proposition 1.2]{Vi2}
we see that $W(\Lat) = W_2\rtimes W_4$.

Since the closure of $\EE_M$ is the fundamental domain of $W_2$, we see that
$\rmO^+(\Lat) = W_2\rtimes \Aut(\EE_M)$. On the other hand, by the previous
paragraph we get $\rmO^+(\Lat) = W(\Lat) \rtimes \Aut(C_M) = 
W_2\rtimes \left(W_4 \rtimes \Aut(C_M)\right)$. The $W_4$-orbit of the chamber $C_M$
is contained in $\EE_M$ because each generator of $W_4$ reflects $C_M$ across
a $(-4)$-wall, hence preserves $\EE_M$. So we
have $W_4\rtimes \Aut(C_M)\subset \Aut(\EE_M)$, and comparing
the two decompositions of $\rmO^+(\Lat)$ we see that this inclusion is
in fact an equality.

The description of $\Bir(M)$ follows directly from Theorem \ref{thm:torelli},
Theorem \ref{thm:inj} and Proposition \ref{prop:hodge}. The fact that $\Gamma_0$ is of index two
in $\Aut(\EE_M)$ follows from the fact that $\Aut(\EE_M)\to \rmO(A_R)\simeq S_3$
is surjective, since, as one checks by a direct computation,
the reflections in the $(-4)$-roots act on $A_R$ by transpositions of non-zero elements.
The fact that $\Aut(\EE_M)$ is infinite follows from the fact that some of the
walls of $C_M$ defined by the $(-4)$-roots do not intersect in the positive cone,
since their product is $\ge 4$ by part (3) of Proposition \ref{prop:chamber}.

What remains to be proved is the equality $\mathrm{Mov}(M) = \overline{\EE_M}$.
It follows from the description of $\Aut(\EE_M)$ obtained above
that $\overline{\EE_M}$ is the union of $W_4$-translates of $\overline{C_M}$,
since $\overline{C_M}\cap \PP_M$ is the fundamental domain for $W(\Lat)$. The interior of
the movable cone is $\EE_M$ by \cite[Lemma 6.22]{Ma}, taking
into account that $\NS(M)$ has maximal rank, hence spans $H^{1,1}(M, \bbR)$.
The cone $\overline{C_M}$
is spanned by a finite number of rational extremal rays. The rays generated
by vectors of positive square correspond to line bundles that are
nef and big on birational models of $M$, hence semiample by \cite[Theorem 6.1]{Ka}
on those birational models, hence movable on $M$. The isotropic
rays correspond to the cusps of $C_M$, and since the latter has finite
volume, every cusp is in the closure of finitely many Kähler-type
chambers contained in $C_M$. This follows from a well known argument
in hyperbolic geometry that we briefly recall. The
Kähler-type chambers are cut out by the walls orthogonal to the vectors
of the fixed square $-4$. Given an isotropic vector $e$ defining a cusp of $C_M$,
we can consider a small horoball at the cusp, so that any $(-4)$-wall entering
this horoball will pass through the cusp. Therefore, the walls form a locally
finite affine arrangement on the horosphere. The intersection of the image
of $C_M$ in the hyperbolic space with the horosphere is a convex polyhedron of finite volume,
therefore bounded, hence the finiteness of the Kähler-type
chambers having $e$ in their closure.

So the isotropic rays of $\overline{C_M}$ are spanned by classes of
line bundles that are nef on some birational model of $M$.
Such bundles induce Lagrangian
fibrations on those birational models, as follows from 
\cite[Theorem 3.8]{SV} and \cite[Lemma 2.1 and Theorem 2.2]{MO},
therefore the bundles are movable on $M$. The same holds true for the extremal
rays that generate the $W_4$-translates of $\overline{C_M}$.
Therefore the movable cone contains the union of those translates.

Since the projectivisation of the Weyl chamber $C_M$ has finite volume,
any rational isotropic ray defines the cusp of a $W(\Lat)$-translate of $C_M$.
If such a ray is contained in $\mathrm{Mov}(M)$, then
it is spanned by the class of a movable line bundle $\LL$.
This holds because the isotropic rays are extremal for the closure
of the positive cone, and the movable cone is contained in that closure.
The bundle $\LL$ has non-negative intersection index with any rational
curve that sweeps out a prime exceptional divisor in $M$,
so the class of $\LL$ has non-negative intersection with all
the $(-2)$-roots that define the walls of $\EE_M$.
It follows that the ray is contained in a $W_4$-translate of $\overline{C_M}$,
and the movable cone equals the union of the translates.
This completes the proof.
\end{proof}

\subsection{The centre of the Weyl chamber and biholomorphic automorphisms}\label{sec:centre}

For an OG10-type manifold $M$ from Theorem \ref{thm:main} the Weyl chamber
$C_M$ is cut out in the positive cone $\PP_M$ by the walls defined as orthogonal
complements to the $(-2)$- and $(-4)$-roots of $\Lat$. The chamber $C_M$ is further divided
into Kähler-type chambers by the orthogonal complements to the type (3) Hodge MBM classes
from Theorem \ref{thm:mbm2}, i.e. by the $(-4)$-vectors of divisibility one
in $\Lat$. Such vectors are not roots of the lattice, and the configuration
of type (3) walls is harder to control.

We will describe a subset of the type (3) walls that pass through a certain
point of the chamber that we call its \emph{centre}. The latter is defined
as the unique primitive vector in $\Lat\cap C_M$ that is fixed by $\Aut(C_M)$.
Such a vector exists, because the cone $C_M$ is convex and the group $\Aut(C_M)$
is finite. Indeed, to find the centre, one may take the primitive vector
proportional to the sum of the vectors in $C_M\cap \Lat$ that form an $\Aut(C_M)$-orbit.
The fixed vector is unique up to rescaling for the following reason.
The $(-2)$-roots defining the walls of $C_M$ form a single $\Aut(C_M)$-orbit,
and by Remark \ref{rem:roots} they span $\Lat\otimes \bbQ$. So the $\Aut(C_M)$-module
$\Lat\otimes\bbQ$ is a quotient of the permutation module $\bbQ^{42}$. The 
invariant subspace of the latter module is one-dimensional, hence the uniqueness.

To describe the centre of $C_M$ more explicitly, we will use Borcherds's construction
of $\Lat$ as a sublattice of $\II_{1,25} = \Lambda(-1)\oplus U$, where $\Lambda$
is the Leech lattice. The construction first appeared in \cite{Bo1} and was used in \cite{DK}.
Let us first recall Conway's description of the Weyl chamber of $\II_{1,25}$ given in \cite{Co}.
We will denote the elements of $\II_{1,25}$ by triples $(x,a,b)$, where $x\in\Lambda(-1)$
and $(a,b)\in U$ with the product in $U$ given by
$\bigl(\begin{smallmatrix}0&1\\1&0\end{smallmatrix}\bigr)$.
We define the \emph{Weyl vector} to be $w = (0,0,1)$ and a \emph{Leech root}
to be a root $r\in \II_{1,25}$ such that $(r,w)=1$. Leech roots are of 
the form $(x,1,-1-(x,x)/2)$ for $x\in \Lambda(-1)$; they are the simple roots
that define the walls of the Weyl chamber that we will denote by $C_{26}\subset \II_{1,25}\otimes \bbR$.
The group $\Aut(C_{26})$ fixes the Weyl vector and is isomorphic to the group
of affine automorphisms of the Leech lattice. The lattice $\Lat$ is described
in \cite{Bo1} as the orthogonal complement of a rank four sublattice $S\subset \II_{1,25}$,
with $S\simeq D_4$. In \cite[Lemma 3.1]{DK} $S$ is described as the span of four
Leech roots corresponding to $\lambda_i\in \Lambda(-1)$, $i=0,\ldots,3$, with
$\lambda_0 = 0$ and $(\lambda_i,\lambda_i) = -6$ for $i\ge 1$. The Weyl chamber
of $\Lat$ is then given by $\Cham = C_{26}\cap (\Lat\otimes \bbR)$.
The group $\Aut(\Cham)$ can be described as the stabilizer of the sublattice $S$
in $\Aut(C_{26})$. Therefore the group $\Aut(\Cham)$ fixes the orthogonal
projection of $w$ to $\Lat$. We denote this projection by $w'$; it is the
centre of the chamber $\Cham$ and we have $(w',w') = 14$, see \cite[Lemma 4.1]{Bo1}
and \cite[Section 3.3]{DK}.
The centre of the chamber $C_M$ is then a $W(\Lat)$-translate of $w'$.

The above construction allows us to get a description of the orthogonal
complement to the centre $N = (w')^\perp \subset \Lat$. From the above
description, $N$ is the orthogonal complement in $\II_{1,25}$ of
$w = (0, 0, 1)$ and the Leech roots $(0, 1, -1)$ and $(\lambda_i, 1, 2)$,
$i=1,2,3$. Therefore $N$ is the orthogonal complement in
$\Lambda(-1)$ of $\lambda_i$, $i=1,2,3$. The sublattice spanned
in $\Lambda(-1)$ by $\lambda_i$ can be computed using the description of
$\lambda_i$ in \cite[Lemma 3.1]{DK}: the squares of $\lambda_i$ are $-6$
and their pairwise products are $-4$. Denote by $\VV\subset N$ the set
of vectors of square $-4$. All elements of $\VV$ are primitive, because
$N$ is a sublattice of $\Lambda(-1)$, and the minimal square of an element
of the Leech lattice is $4$. The vectors from $\VV$ define the 
walls that pass through the centre of $\Cham$. So these vectors cannot
be roots of $\Lat$, hence they are of type (3) in the
list of Theorem \ref{thm:mbm2}.
One can check that $|\VV| = 20832$.

\begin{lem}\label{lem:action}
The group $\Aut(C_M)$ acts freely on the Kähler-type chambers of $C_M$.
\end{lem}

\begin{proof}
We may assume that $C_M = \Cham$. Given $g\in \Aut(\Cham)$
denote by $\Fix(g)\subset \Lat$ the sublattice
fixed by $g$. We claim that
$$
\bigcup\limits_{g\neq \mathrm{id}} \Fix(g) \subset \bigcup_{v\in \VV} v^\perp.
$$
The claim implies the conclusion of the lemma: if an automorphism $g$
preserves a Kähler-type chamber, it must have a fixed point inside of this
chamber, but all the fixed points are contained in the union of type (3) walls.

The above claim is verified by a direct computation as follows.
The group $\Aut(\Cham)$ admits a description as the full automorphism group
of a bipartite graph with 42 vertices that are in bijection with the $(-2)$-walls
of $\Cham$, see Proposition \ref{prop:chamber}. Using this, we can represent
any $g\in \Aut(\Cham)$ as a matrix using a basis of $\Lat$, e.g. the basis described
in the beginning of Section \ref{sec:bir}, and compute $\Fix(g)$. Listing
all elements of $\VV$, we find that $\Fix(g)\subset v^\perp$ for some $v\in\VV$.
In fact, since $\VV$ is $\Aut(\Cham)$-invariant, it is enough to check the above
inclusion for a single representative of every conjugacy class of $\Aut(\Cham)$.
\end{proof}

\begin{thm}\label{thm:auto}
Let $M$ be a manifold of OG10 deformation type with $\NS(M)\simeq \Lat$.
Then $\Aut(M) = \langle\iota\rangle \simeq \bbZ/2$,
where $\iota$, defined in Proposition \ref{prop:hodge}, is an antisymplectic
involution acting trivially on $\NS(M)$.
\end{thm}

\begin{proof}
The group $\Aut(M)$ is described in terms of the automorphisms
of the Kähler chamber by the Torelli Theorem \ref{thm:torelli} and Theorem \ref{thm:inj}.
We combine it
with the description of the Hodge monodromy group from Proposition \ref{prop:hodge}.
We see that the involution $\iota$ preserves any Kähler chamber, because it
acts trivially on $\NS(M)$, therefore it is induced by a biholomorphic
automorphism of $M$.

To prove that there are no other automorphisms it remains to consider
the action of the group $\Gamma$ from Proposition \ref{prop:hodge}
on the set of Kähler-type chambers. Note that if $g\in\Gamma$ preserves
$\KK_M$, then $g\in\Aut(C_M)$. Lemma \ref{lem:action} then implies that $g=\mathrm{id}$.
This completes the proof.
\end{proof}

\begin{rem}
The pair $(A_2(2),\Lat)$ should have appeared in Table A7 of \cite{BG};
this has been confirmed by the authors (private communication).
It is shown in \cite{BGGG} that the manifolds of OG10 deformation type
do not admit non-trivial étale quotients. Therefore the fixed locus of $\iota$
is a non-empty smooth $5$-dimensional Lagrangian subvariety of $M$.
The quotient $M/\iota$ is a variety of Kodaira dimension zero
with terminal singularities and $\bbQ$-Cartier canonical divisor
$K$ of index two, with $2K\sim 0$.
%It seems that they have been overlooked in loc. cit.
%The omission is, apparently, due to the fact that
%Table A5 in loc. cit. misses the pair $\Lambda^G=[2]^{3}$,
%$\Lambda_G = E_8(-1)^2\oplus U^2\oplus[-2]^3$ (rank 3, $a=3$, $\delta=1$).
%This row in Table A5 would give $L_G\simeq A_2(2)$ and $L^G\simeq\Lat$.
\end{rem}

\section{On computations and the use of AI}\label{sec:compute}

The results presented above do not depend on any heavy computations
and can be verified by hand using the cited results from the
literature, with the only exception of Lemma \ref{lem:action}
that needs to enumerate conjugacy classes of the group
$\mathrm{PSL}_3(\bbF_4)\rtimes \mathrm{D}_{12}$ and the vectors of minimal
square in a rank $21$ sublattice of the Leech lattice.

All the results
presented above, and those available in the literature and used in the proofs,
including the descriptions of the Weyl chambers of various lattices and their
automorphism groups, existence of lattice embeddings and enumeration
of orbits under the group actions have been verified by independent
computations using the implementations of various lattice-theoretic algorithms,
centered around Vinberg's algorithm and its variants, available at
\url{https://github.com/aosoldatenkov/Lattice}. The code has been written
with an AI agent assistance.

We make a few final remarks by listing some further computational results
that have no conceptual explanation so far.

\subsection{On the number of non-isomorphic birational models}
It follows from \cite[Theorem 1.9]{AV2} that $M$ has only finitely
many non-isomorphic birational models.
By the Torelli Theorem \ref{thm:torelli} the birational models of $M$
are in bijection with the $\Bir(M)$-orbits of the Kähler-type chambers
in $\EE_M$.
Let $G\subset \Aut(C_M)$ be the preimage of the even permutations
under the map $\Aut(C_M)\to \rmO(A_R)\simeq S_3$.
The latter map is surjective, as one can check by a direct computation,
so $G$ is of index two in $\Aut(C_M)$.
It follows from Theorem \ref{thm:bir} that
$\Bir(M)$-orbits of the chambers in $\EE_M$ correspond to
$G$-orbits of the chambers in $C_M$,
because $W_4$ acts simply transitively on the Weyl chambers in $\EE_M$.

By Lemma \ref{lem:action}, to compute the number of $G$-orbits of the chambers,
it would suffice to list all Kähler-type chambers of $C_M$, i.e. describe
the complement in $C_M$ of the hyperplane arrangement defined by
the type (3) walls (in the sense of Theorem \ref{thm:mbm2}).
As was explained in Section \ref{sec:centre}, the type (3) hyperplanes
passing through the centre of $C_M$ are orthogonal to the $(-4)$-vectors
of a certain sublattice of the Leech lattice; there are 20832 such
vectors. One can also observe that not all of the type (3) walls pass
through the centre of $C_M$. We were not able to compute the exact
number of orbits of the Kähler-type chambers. A provable lower bound
for the number of birational models of $M$ that was obtained computationally is
$2\,905\,404$, but this bound is very unlikely to be anywhere close to exact;
rough estimates suggest that the actual number can be as large as $\sim\!10^{53}$,
or even larger.

\subsection{On Lagrangian fibrations} Some of the birational models of $M$
admit Lagrangian fibrations. More precisely, the chamber $C_M$ has
$18$ $G$-orbits of cusps. One can check that a Kähler-type chamber
contains at most one cusp in its closure, and there are some chambers
without cusps (for example, all the chambers adjacent to the centre of $C_M$).
The Lagrangian fibrations corresponding to the cusps are not of the type already
considered in the literature, but can be obtained from the known constructions
in the limit; they are expected to be compactifications of the
intermediate Jacobian fibration for the cubic fourfolds with ADE singularities.

%%%%%%%%%%%%%%%%%%%%%%%%%%%%%%%%%%%%%%%%%%%%%%%%%%%%%%%%%%%%%%%%%%%%%%%%%%%%%%%

\end{document}